\documentclass[11pt]{amsart}

\usepackage[mathscr]{eucal}
\usepackage{amssymb}
\usepackage{latexsym}
\usepackage{amsthm}
\usepackage{amsmath}
\usepackage{graphicx}
\usepackage{psfrag}
\usepackage{color}
\usepackage{todonotes}

\newtheorem{thm}{Theorem}[section]
\newtheorem{defn}[thm]{Definition}

\newtheorem{lem}[thm]{Lemma}
\newtheorem{rem}[thm]{Remark}
\newtheorem{ex}[thm]{Example}
\newtheorem{cor}[thm]{Corollary}
\newtheorem{prop}[thm]{Proposition}

\numberwithin{equation}{section}
\newcommand{\A}{\mathcal{A}}
\newcommand{\B}{{\mathcal B}}
\newcommand{\C}{{\mathcal C}}

\newcommand{\E}{{\mathcal E}}

\newcommand{\bC}{\mathbb{C}}
\newcommand{\R}{{\mathbb R}}

\newcommand{\cH}{{\mathcal H}}

\newcommand{\cL}{{\mathcal L}}

\newcommand{\bof}{\mathbf{f}}

\newcommand{\dom}{\operatorname{dom}}
\newcommand{\cod}{\operatorname{cod}}

\newcommand{\la}{\langle}
\newcommand{\ra}{\rangle}

\newcommand{\lam}{\lambda}
\newcommand{\w}{\omega}
\newcommand{\vp}{\varphi}

\newcommand{\bx}{\boldsymbol{x}}
\newcommand{\by}{\boldsymbol{y}}

\title[Positive definite kernels and dagger categories]{Positive Definite Kernels, Dagger Categories and Category Algebras
}
\author{Kenta Kojin, Hayato Saigo and Michio Seto}

\address{
KK: Japan Coast Guard Academy, Kure 737-8512, Japan
}
\email{m20016y@math.nagoya-u.ac.jp}

\address{
HS: ZEN University, Zushi 249-0007
}
\email{hayato\_saigo@zen.ac.jp}

\address{
MS: National Defense Academy of Japan, Yokosuka 239-8686, Japan 
}
\email{mseto@nda.ac.jp}
\date{\today}


\begin{document}

\begin{abstract}
We prove a Kolmogorov decomposition theorem for hermitian kernels over a $^{\ast}$-rig \(R\) (a ring without negatives, with a contravariant involution) with a positive structure. The kernel entries are
linear maps from a unital $^{\ast}$-algebra \(\mathcal{A}\) to the adjointable operators
on a pre-Hilbert \(R\)-module, with scalars in a common central
$^{\ast}$-subrig of \(\mathcal{A}\) and \(R\). Complete positive definiteness is
equivalent both to a reproducing module realization and to a Kolmogorov
factorization 
through a unital
$^{\ast}$-representation of \(\mathcal{A}\). 
Our main application is a Naimark-type dilation for a small dagger category.
\end{abstract}

\maketitle


\section{Introduction}

Positive definite kernels and their reproducing kernel Hilbert spaces are a basic device that connects analysis, probability and, more recently, machine learning. Over the last two decades, operator-valued and Hilbert C*-module-valued generalizations have been introduced independently in a number of areas: the Schur class and transfer function realization in multivariable operator theory \cite{BBFH}, 
product systems of Hilbert modules and the theory of $E_0$-semigroups \cite{BBLS,Ske}, dilation theory for completely positive maps \cite{Pau}, and kernel mean embeddings and other kernel methods for data analysis \cite{HIIKKK,Mos}.
 
These developments share a common formal core, but the notion of a \emph{reproducing kernel Hilbert C*-module} itself is not uniform in the literature. The kernel may take values in a C*-algebra, in the adjointable operators on a Hilbert module, or in the space of linear maps between two algebras; the module may be complete or merely pre-Hilbert; positivity may be required in the plain or in the completely positive sense. As a result, the logical relations among the existing theorems are not always transparent, and each new setting tends to be developed from scratch.
 
In the present paper we provide a framework that is general enough to contain these variants simultaneously. We work over a $^{\ast}$-rig (a ring without negatives, with a contravariant involution) with a positive structure, and over pre-Hilbert modules. 

Ay and Gheondea~\cite[Proposition~3.6]{AG} obtained a Kolmogorov
decomposition and a reproducing kernel realization, without passing
to a completion, for invariant kernels with values in the adjointable
operators on modules over ordered complex \(*\)-algebras.
Our central result, Theorem~\ref{thm:2-2-0}, gives a Kolmogorov
decomposition for hermitian completely positive definite kernels
over a \(*\)-rig with a positive structure, where addition need not
admit inverses. The reproducing module consists of finite sums of
kernel sections: by the reproducing identity, pairings with these
sections determine each function pointwise and hence separate the
elements of the module. Applied to the category algebra of a small
dagger category with finitely many objects, this construction yields
a Naimark-type dilation. The identity arrows act as orthogonal
projections, and restricting the represented arrows to their ranges
gives the dilating dagger functor
(Theorem~\ref{thm:category-dilation}).




We prove the decomposition theorem in Section~\ref{sec:kernels}. Let \(E\) be a
pre-Hilbert module over a $^{\ast}$-rig \(R\) with a positive structure, and let
\(\mathcal{A}\) be a unital $^{\ast}$-algebra over a common central $^{\ast}$-subrig
\(S\subseteq Z(R)\cap Z(\mathcal{A})\). For a set \(\Omega\), let \(K(\w,\w')\), with
\(\w,\w'\in\Omega\), be \(S\)-linear maps from \(\mathcal{A}\) to the adjointable operators
on \(E\). For hermitian \(K\), Theorem~\ref{thm:2-2-0} shows that complete
positive definiteness is equivalent both to the existence of a reproducing
module on \(\Omega\times \mathcal{A}\), and to a factorization
\[
                  K(\w, \w')[a]= G(\w)\pi(a)G(\w')^*,
\]
where \(\pi\) is a unital $^{\ast}$-representation on a pre-Hilbert
\(R\)-module \(H\) and each \(G(\w):H\to E\) is adjointable. The point is
that ordinary positive definiteness of
\(k((\w,a),(\w',a'))=K(\w,\w')[aa'^*]\) is exactly complete positive definiteness
of \(K\). Theorem~\ref{thm:1-1} constructs the reproducing module from finite
sums of sections of \(k\). Right translation in the \(\mathcal{A}\)-variable gives
\(\pi\), and evaluation at \((\w,1_{\mathcal{A}})\) gives \(G(\w)\).

In Section~\ref{sec:cstar} we specialize the coefficient rig \(R\) to a complex
unital pre-C*-algebra with its canonical positive cone. Here
\(S=\mathbb C\), and \(\mathcal{A}\) may still be any complex unital $^{\ast}$-algebra.
Polarization gives hermitian symmetry, so complete positive definiteness
alone suffices for the decomposition (Theorem~\ref{thm:2-2}).
Specializing \(\mathcal{A}\), \(R\), and \(E\) recovers the realizations in
\cite{BBFH,Mos} after completion where appropriate, and the
algebra-valued kernels studied in~\cite{HIIKKK}. For bounded adjointable
values the positivity test agrees with Skeide's criterion~\cite{Ske}.

In Section~\ref{sec:products} we consider products of kernels. Even on a two-point set,
entrywise multiplication of operator-valued positive definite kernels can
destroy positivity. Entrywise composition has a different behavior.
For two completely positive definite kernels whose values compose through
a unital C*-algebra, Theorem~\ref{thm:4-1} proves complete positive
definiteness on the product of their index sets. The input algebra may
be any complex unital $^{\ast}$-algebra, and the output operators act on a
pre-Hilbert module over a unital pre-C*-algebra. For a common index
set, restriction to the diagonal gives the Schur product
\((x,y)\mapsto L(x,y)\circ K(x,y)\) (Corollary~\ref{cor:4-1}).
This extends the unital case of the composition result
in~\cite[Theorem~3.4.2]{BBLS} and recovers Krishna's Schur product theorem
for commutative unital C*-algebras~\cite{Kri}.

In Section~\ref{sec:dilation} we prove our main application, a Naimark-type dilation theorem for dagger categories. Let \(\mathcal C\) be a
small dagger category with finitely many objects. Suppose \(\phi\) assigns
to each arrow an adjointable operator on a fixed pre-Hilbert \(R\)-module
\(E\), preserves adjoints, and makes \([\phi(c_i c_j^\dagger)]_{i,j}\)
positive in the quadratic-form sense for every finite family of arrows with
a common source. Extending \(\phi\) linearly to the category algebra
\(Z(R)[\mathcal C]\)~\cite{Sai} gives a completely positive definite kernel
on a singleton. Theorem~\ref{thm:2-2-0} therefore supplies a representation
of the algebra. The identity arrows act as mutually orthogonal projections whose sum
is the identity. Restricting the represented arrows to the ranges of these projections gives
a dagger functor \(\rho\). The same projections give adjointable maps \(V_X:E\to\rho(X)\) such that
\[
          \phi(c)=V_Y^*\rho(c)V_X \qquad (c:X\to Y).
\]
For a discrete group and a
Hilbert space \(E\), completion gives the classical unitary dilation
\cite[Theorem~4.8]{Pau}. For dilations on $^{\ast}$-semigroupoids in the
Hilbert space setting, see Gheondea and Udrea~\cite{GU}.

\section{Positive definite kernels over $^{\ast}$-rigs}\label{sec:kernels}
We first construct the reproducing module of an operator-valued positive
definite kernel (Theorem~\ref{thm:1-1}). Applying this construction on
\(\Omega\times\A\) gives the decomposition of completely positive definite
kernels in Theorem~\ref{thm:2-2-0}.

\subsection{Positive definite kernels}
We begin with a very general setting and summarize the algebraic aspect of positive definite functions. 

We introduce basic notions in this subsection, based on \cite{Sai}.

\begin{defn}[Rig]
A rig $R$ is a set with two binary operations called addition and multiplication such that

\begin{enumerate}
    \item $R$ is a commutative monoid with respect to  addition with the unit $0$,
    \item $R$ is a monoid with respect to multiplication with the unit $1$,
    \item $r''(r'+r)=r''r'+r''r, \: (r''+r')r=r''r+r'r$ for any $r,r',r''\in R$ (Distributive law),
    \item $0r=0, \: r0=0$ for any $r\in R$ 
    (Absorption law).
\end{enumerate}

\end{defn}

Note that in general a rig can be noncommutative. A (unital) ring is a rig with negative elements. The term rig comes from ``ring without negatives''.

A subrig of $R$ is a subset of $R$ closed under rig operations (addition, multiplication and taking their units). Among subrigs of a rig $R$, the center $Z(R)$ is important in noncommutative contexts:

\begin{defn}[Center]
A subrig $Z(R)$ of a rig $R$ defined as the set of elements which are commutative with all the elements in $R$ is called the center of $R$.  
\end{defn}

A rig $R$ is commutative if and only if $Z(R)=R$.

Based on the notion of rigs, we define the notion of modules and algebras over rigs.

\begin{defn}[Module over Rig]
A commutative monoid $M$ under addition with unit $0$ together with a left action of $R$ on $M$ $(r,m)\mapsto rm$ is called a left module over $R$ if the action satisfies the following conditions:
\begin{enumerate}
    \item $r(m'+m)=rm'+rm, \: (r'+r)m=r'm+rm$ for any $m,m'\in M$ and  $r,r'\in R$.
    \item $0m=0, \: r0=0 $ for any $m\in M$ and $r \in R$.
\end{enumerate}

Dually we can define the notion of right module over $R$.

Let $M$ be a left and right module over $R$. $M$ is called an $R$-bimodule if 
\[
r'(mr)=(r'm)r
\]
holds for any $r,r'\in R$ and $m\in M$.
The left/right action above is called the scalar multiplication.
\end{defn}


\begin{defn}[Algebra over Rig]
A bimodule $A$ over $R$ is called an algebra over $R$ if it is also a rig with respect to its own multiplication which is compatible with scalar multiplication, i.e., 
\[
(r'a')(ar)=r'(a'a)r, \; (a'r)a=a'(ra)
\]
for any $a,a' \in A$ and $r,r'\in R$.
\end{defn}


For the main application of the present paper, we need the involution structure on algebras:

\begin{defn}[Involution on Rig]\label{involution on rig}
Let $R$ be a rig. An operation $(\cdot)^{\ast}$ on $R$ preserving addition and 
covariant (resp. contravariant) 
with respect to multiplication is said to be a 
covariant (resp. contravariant) 
involution on $R$ when $(\cdot)^{\ast} \circ (\cdot)^{\ast}$ is equal to the identity function on $R$. A rig with contravariant involution is called a $^{\ast}$-rig.
\end{defn}

\begin{defn}[Involution on Algebra]\label{involution of algebra}
Let $R$ be a rig with a covariant (resp. contravariant) involution $\overline{(\cdot)}$ and let $A$ be an algebra over $R$.
A covariant (resp. contravariant) involution $(\cdot)^{\ast}$ on $A$ as a rig is said to be a covariant (resp. contravariant) involution on $A$ as an algebra over $R$ if it is compatible with scalar multiplication, i.e., 
\[
(r'ar)^{\ast}=\overline{r'}a^{\ast}\overline{r} \:\:\: \text{(covariant case)},\:\:\: 
(r'ar)^{\ast}=\overline{r}a^{\ast}\overline{r'} \:\:\: \text{(contravariant case)}. 
\]
An algebra $A$ over a $^{\ast}$-rig $R$ with contravariant involution is called a $^{\ast}$-algebra over $R$.
\end{defn}

For a $^{\ast}$-rig we can define positivity structure as follows:

\begin{defn}[Positivity]
Let $R$ be a $^{\ast}$-rig equipped with a contravariant involution $(\cdot)^*$. 
A subset $R_+$ of $R$ is called a positive structure on $R$ if $(1)$ $0, 1\in R_+$, $(2)$ $r+r'\in R_+$ for any $r,r'\in R_+$, $(3)$ for $r,r'\in R_+$, $r+r'=0$ implies $r=r'=0$, and $(4)$ $r^*r\in R_+$ for any $r\in R$.
\end{defn}

Typical examples are $(\bC, \R_{\ge 0})$ and $(\R, \R_{\ge 0})$. Moreover, every unital pre-C*-algebra has a canonical positive structure. An element $a$ in a unital pre-C*-algebra $\B$ is {\bf positive}, denoted by $a\ge 0$, if there exists an element $b$ in the completion of $\B$ such that $a=b^*b$. The set $\B_+$ of all positive elements in $\B$ forms a positive structure on $\B$. See \cite[Chapter 1 and Appendix A.7]{Ske} for pre-Hilbert C*-modules and pre-C*-algebras.

\begin{defn}
Let $R_+$ be a positive structure on a $^{\ast}$-rig $R$ equipped with a contravariant involution $(\cdot)^*$. 
A {\bf semi-Hilbert $R$-module} is a right $R$ module $E$ with a sesquilinear form, i.e., a function $\langle \cdot, \cdot\rangle:E\times E\rightarrow R$ satisfying
\begin{align*}
\langle v'', v'r'+vr\rangle&=\langle v'', v'\rangle r'+\langle v'', v\rangle r,\\
\langle v', v\rangle&=\langle v,v'\rangle^*,\\
\langle v,v\rangle&\in R_+,\\
\end{align*}
for any $v,v',v''\in E$ and $r,r'\in R$.

A semi-Hilbert $R$-module $E$ is a \textbf{pre-Hilbert $R$-module} if the following non-degeneracy condition holds: $\langle u, v\rangle=\langle u, v'\rangle$ for all $u\in E$ implies $v=v'$.
\end{defn}

\begin{rem}\label{rem:separated-quotient}\upshape
Let $E$ be a semi-Hilbert $R$-module. 
Then, it is not difficult to see that the quotient $R$-module 
\[
\E=E/\sim
\]
by the equivalence relation $\sim$ defined as
\[v\sim v' \Leftrightarrow \langle u, v\rangle=\langle u, v'\rangle \:\text{for all} \:u\]
is a pre-Hilbert $R$-module. 
\end{rem}

\begin{prop}\label{prop:2.1}
Let $E$ be a semi-Hilbert $R$-module. Then, 
\[
\langle v'r, v\rangle=r^*\langle v', v\ra\] 
holds for any $v,v'\in E$ and $r\in R$. 

\begin{proof}
Let $v$ and $v'$ be any elements in $E$. Then, we have
\[
\langle v'r,v\rangle =\langle v,v'r\rangle^{\ast} 
=(\langle v,v'\rangle r)^{\ast}=r^{\ast}\langle v',v\rangle. 
\]
\end{proof}
\end{prop}


\begin{defn}
Let $E$ and $F$ be semi-Hilbert $R$-modules. A mapping $T:E\rightarrow F$ is said to be {\bf adjointable} if there exists a mapping $T^*:F\rightarrow E$ such that
\[
\langle Tv, u\rangle=\langle v, T^*u\rangle
\]
holds for any $u\in F$ and $v\in E$.
\end{defn}


The following follows from Proposition \ref{prop:2.1}.
\begin{prop}\label{prop:1-2}
Suppose that $E$ and $F$ are pre-Hilbert $R$-modules. 
Let $T:E\rightarrow F$ be an adjointable mapping. Then $T$ must be $R$-linear. Moreover, its adjoint $T^*:F\rightarrow E$ is unique. 
\end{prop}

\begin{proof}
For any $v,v'\in E$ and $u\in F$, we have
\begin{align*}
\la T(v+v'), u\ra
&=\la v+v', T^*u\ra\\
&=\la v, T^*u\ra+\la v', T^*u\ra\\
&=\la Tv, u\ra+\la Tv', u\ra\\
&=\la Tv+Tv', u\ra.
\end{align*}
Since $u\in F$ is arbitrary, we have $T(v+v')=Tv+Tv'$. 
Moreover, for any $v\in E$, $r\in R$ and $u\in F$, we have
\begin{align*}
\la T(vr), u\ra&=\la vr, T^*u\ra =r^*\la v, T^*u\ra=r^*\la Tv, u\ra=\la (Tv)r, u\ra.
\end{align*}
Therefore, $T$ is $R$-linear.
It is easy to check that $T^*$ is unique.
\end{proof}

For semi-Hilbert $R$-modules $E$ and $F$,  
the set of all adjointable (right) $R$-linear operators from $E$ to $F$ is denoted by $\cL_R^a(E,F)$. We write $\cL_R^a(E)$ for $\cL_R^a(E, E)$. If $E$ is a pre-Hilbert $R$-module, then $\cL_R^a(E)$ becomes a $^*$-algebra over $Z(R)$ under the left and right actions defined by 
\[
(rT)v=(Tr)v:=(Tv)r\;\;\;\;(T\in\cL_R^a(E), r\in Z(R), v\in E).
\] 
Indeed, for any $T\in \cL_R^a(E)$, $r,r'\in Z(R)$, $v,v'\in E$, we have
\begin{align*}
\la (r'Tr)v, v'\ra&=\la (Tv)(r'r), v'\ra=(r'r)^*\la v, T^*v'\ra\\
&=\la v, T^*v'\ra r^*r'^*\;\;\;\;(\text{by $r,r'\in Z(R)$})\\
&=\la v, (T^*v')r^*r'^*\ra=\la v, (r^*T^*r'^*)v'\ra.
\end{align*}


\begin{defn}\label{defn:1-3}
Let $R$ be a $^{\ast}$-rig
together with a positive structure $R_+\subset R$. Let $\Omega$ be a set and let $E$ be a semi-Hilbert $R$-module. A function $k:\Omega\times \Omega\rightarrow \cL_R^a(E)$ is said to be {\bf positive definite} if
\[
\sum_{i,j=1}^n\la e_i, k(\w_i, \w_j)e_j\ra\in R_+
\]
for all choices of finitely many elements $\w_1,\ldots,\w_n\in\Omega$, $e_1,\ldots,e_n\in E$.
\end{defn}

\begin{defn}\label{defn:1-4}
A function $k:\Omega\times \Omega\rightarrow \cL_R^a(E)$ is called an {\bf hermitian kernel} if
\[
\la k(\w', \w)e, e'\ra=\la e, k(\w, \w')e'\ra
\]
holds for all $\w, \w'\in\Omega$, $e,e'\in E$.
\end{defn}

\begin{thm}\label{thm:1-1}
For an hermitian kernel $k:\Omega\times \Omega\rightarrow \cL_R^a(E)$, the following statements are equivalent:
\begin{enumerate}
\item $k$ is positive definite.

\item 
For any $\w'\in\Omega$, 
we define $k_{\w'}:\Omega\rightarrow \cL_R^a(E)$ as
\[
k_{\w'}(\w):=k(\w, \w').
\]
Then 
\[
H:=\mathrm{span}\{k_{\w'}(\cdot)e'\cdot r\;|\;\w'\in \Omega, e'\in E, r\in R\}
\]
is a semi-Hilbert $R$-module consisting of $E$-valued functions on $\Omega$. Moreover, 
for any $\w'\in\Omega$, 
\[
\la k_{\w'}(\cdot)e', f\ra_H=\la e', f(\w')\ra_{E}
\]
for all $e'\in E$ and $f\in H$.


\item $k$ has a Kolmogorov decomposition in the following sense: There exist a semi-Hilbert $R$-module $H$ and a mapping $\Omega\times  E\ni(\w, e)\mapsto v_{\w, e}\in H$ such that
\[
\la e, k(\w, \w')e'\ra_{E}=\la v_{\w, e}, v_{\w', e'}\ra_H
\]
holds for all $e,e'\in E$, $\w, \w'\in \Omega$.
\end{enumerate}
If $E$ is a pre-Hilbert $R$-module, then the module $H$ constructed above is also a pre-Hilbert $R$-module.
\end{thm}

\begin{proof}
Suppose condition (i) holds. 
Let $H$ be the set of all functions of the form 
\[
\sum_{i=1}^n k_{\w_i}(\cdot)e_i\cdot r_i\quad (n\in {\mathbb N}, \w_i\in\Omega, e_i\in E, r_i\in R).
\]
We include the empty sum. Since each $k(\w,\w_i)$ is right $R$-linear by the definition of $\cL_R^a(E)$, $k_{\w_i}(\cdot)e_i\cdot r_i=k_{\w_i}(\cdot)(e_i r_i)$ even if $E$ is degenerate.
Let $f$ be a function in $H$. Then, 
obviously, 
\[
(f\cdot r)(\w):=f(\w)r
\]
defines a right action of $R$.
We define a sesquilinear form $\la\cdot, \cdot \ra_H:H\times H\rightarrow R$ by
\[
\left\la \sum_ik_{w_i}(\cdot)e_i, \sum_jk_{w_j'}(\cdot)e_j'\right\ra_H:=\sum_{i,j}\la e_i, k(\w_i, \w_j')e_j'\ra_{E}.
\]
We note that this sesquilinear form is well defined. In fact, 
if 
\[
\sum_{i}k_{\w_i}(\cdot)e_i=\sum_{m}k_{\lam_m}(\cdot)\varepsilon_m\quad \text{and} \quad\displaystyle \sum_{j}k_{\w_j'}(\cdot)e_j'=\sum_{n}k_{\lam_n'}(\cdot)\varepsilon_n',\] 
then we have
\begin{align*}
&\left\la \sum_ik_{w_i}(\cdot)e_i, \sum_jk_{w_j'}(\cdot)e_j'\right\ra_H\\
&=\sum_{i,j}\la e_i, k(\w_i, \w_j')e_j'\ra_{E}\\
&=\sum_i\left\la e_i, \sum_j k_{\w_j'}(\w_i)e_j'\right\ra_{E}\\
&=\sum_i\left\la e_i, \sum_n k_{\lam_n'}(\w_i)\varepsilon_n'\right\ra_{E}\\
&=\sum_{i,n}\la e_i, k(\w_i, \lam_n')\varepsilon_n'\ra_{E}\\
&=\sum_{i,n}\la k(\lam_n', \w_i)e_i, \varepsilon_n'\ra_{E}\;\;\;\;(\text{because $k$ is hermitian})\\
&=\sum_{n}\left\la \sum_i k_{\w_i}(\lambda_n')e_i, \varepsilon_n'\right\ra_{E}\\
&=\sum_n\left\la \sum_mk_{\lam_m}(\lam_n')\varepsilon_m, \varepsilon_n'\right\ra_{E}\\
&=\sum_{m,n}\la k(\lam_n', \lam_m)\varepsilon_m, \varepsilon_n'\ra_{E}\\
&=\sum_{m,n}\la \varepsilon_m, k(\lam_m, \lam_n')\varepsilon_n'\ra_{E}\;\;\;\;(\text{because $k$ is hermitian})\\
&=\left\la \sum_m k_{\lam_m}(\cdot)\varepsilon_m, \sum_nk_{\lam'_n}(\cdot)\varepsilon_n'\right\ra_H.
\end{align*}
Since $k$ is positive definite, $(H, \la\cdot, \cdot\ra)$ becomes a semi-Hilbert $R$-module.
Let $f=\sum_{i=1}^nk_{\w_i}(\cdot)e_i$
be any function in $H$. 
Then, we get
\begin{align*}
\la k_{\w'}(\cdot)e', f\ra_H
&=\left\la k_{\w'}(\cdot)e', \sum_{i=1}^nk_{\w_i}(\cdot)e_i\right\ra_H\\
&=\sum_{i=1}^n\la e', k(\w', \w_i)e_i\ra_{E}\\
&=\left\la e', \sum_{i=1}^n k_{\w_i}(\w')e_i\right\ra_{E}\\
&=\la e', f(\w')\ra_{E}.
\end{align*}
Thus, we have (ii). 

Suppose condition (ii) holds. Set $v_{\w, e}:=k_{\w}(\cdot)e\in H$. Then, we have
\begin{align*}
\la v_{\w,e}, v_{\w', e'}\ra_H=\la k_{\w}(\cdot)e, k_{\w'}(\cdot)e'\ra_H=\la e, k(\w, \w')e'\ra_{E}.
\end{align*}
Hence we have (iii). 

Suppose condition (iii) holds. Then, we have
\begin{align*}
\sum_{i,j=1}^n\la e_i, k(\w_i, \w_j)e_j\ra_{E}&=\sum_{i,j=1}^n\la v_{\w_i, e_i}, v_{\w_j, e_j}\ra_H\\
&=\left\la \sum_{i=1}^n v_{\w_i, e_i}, \sum_{j=1}^nv_{\w_j, e_j}\right\ra_H\in R_+.
\end{align*}
Hence we have (i). 
This completes the proof of the equivalence.

Let us show the semi-Hilbert $R$-module $H$ above is actually a pre-Hilbert $R$-module when $E$ is a pre-Hilbert $R$-module. 
Suppose that $\la h, f\ra_H=\la h, f'\ra_H$ holds for any $h\in H$. 
In particular, we have 
\[
\la e', f(\w')\ra_E= \la k_{\w'}(\cdot)e', f\ra_H=\la k_{\w'}(\cdot)e', f'\ra_H=\la e', f'(\w')\ra_E
\]
for all $\w'\in\Omega$ and $e'\in E$. Since $E$ is non-degenerate, we obtain $f=f'$.
\end{proof}




Even for semi-Hilbert $E$, passing to the pre-Hilbert quotient of $H$ by the congruence in Remark~\ref{rem:separated-quotient} preserves the pairings in (iii). For pre-Hilbert $E$, the function module in (ii) itself is nondegenerate, as shown above.

\subsection{Completely positive definite kernels}
Let $S$ be a $^{\ast}$-subrig of $Z(R)$ and let $\A$ be a unital $^{\ast}$-algebra over $S$. We assume that the scalar map is injective and regard $S$ as a subset of $\A$ under the identification $S\ni s\mapsto 1_{\A}\cdot s\in\A$. We assume that
\begin{equation}\label{eq:2-1}
S\subset Z(R)\cap Z(\A).
\end{equation}
Let $E$ be a semi-Hilbert right $R$-module, 
and let $\cL_S(\A, \cL_R^a(E))$ denote the space of all $S$-linear operators from $\A$ into $\cL_R^a(E)$.
In the next section, we will discuss the case where $R$ is a unital pre-C*-algebra, $E$ is a pre-Hilbert $R$-module, $S=\bC$ and $\A$ is a unital $^{\ast}$-algebra over $\bC$.
Throughout this paper, for any $T\in \cL_S(\A, \cL_R^a(E))$, $a\in \A$ and $e\in E$, 
$(T(a))(e)$ is denoted by $T[a]e$.

\begin{defn}\label{defn:1-5}
Let $\Omega$ be a set.
A function $K:\Omega\times\Omega\rightarrow \cL_S(\A, \cL_R^a(E))$ is said to be {\bf completely positive definite} if 
\[
\sum_{i,j=1}^n\la e_i,K(\w_i, \w_j)[a_ia_j^*]e_j\ra_{E}\in R_+
\]
for all choices of finitely many elements $\w_1,\ldots,\w_n\in\Omega$, $a_1,\ldots, a_n\in \A$ and $e_1,\ldots, e_n\in E$. 
\end{defn}

\begin{prop}\label{prop:2-11}
A function $K:\Omega\times \Omega\rightarrow \cL_{S}(S, \cL_R^a(E))$ is completely positive definite if and only if
\[
\sum_{i,j=1}^n\la e_i,K(\w_i, \w_j)[1_S]e_j\ra_{E}\in R_+
\]
for all $e_1,\ldots, e_n\in E$, and all collections of distinct points $\w_1,\ldots, \w_n\in\Omega$.
\end{prop}

\begin{proof}
Note that the elements $e_i$ are not required to be distinct.
To see the if part, for any $\w_1,\ldots, \w_n\in \Omega$, let $\{\w_1',\ldots, \w_m'\}$ to be the set of distinct elements of $\{\w_1, \ldots, \w_n\}$. For any $i\in\{1,\ldots, n\}$, we set $\phi(i)\in\{1,\ldots, m\}$ to be the unique index satisfying $\w_i=\w_{\phi(i)}'$. 
Then, for arbitrary $\w_1,\ldots, \w_n\in\Omega$, $a_1,\ldots, a_n\in S$, $e_1,\ldots, e_n\in E$, we have
\begin{align*}
&\sum_{i,j=1}^n\la e_i,K(\w_i, \w_j)[a_ia_j^*]e_j\ra\\
&=\sum_{k,\ell=1}^m\sum_{\substack{i\in \phi^{-1}(k)\\
j\in\phi^{-1}(\ell)}}\la e_i, K(\w_{i}, \w_{j})[a_{i}a_{j}^*]e_{j}\ra\\
&=\sum_{k,\ell=1}^m\sum_{\substack{i\in \phi^{-1}(k)\\
j\in\phi^{-1}(\ell)}}\la e_i, (K(\w_k', \w_{\ell}')[1_S]a_{i}a_{j}^*)e_{j}\ra\\
&=\sum_{k,\ell=1}^m\sum_{\substack{i\in \phi^{-1}(k)\\
j\in\phi^{-1}(\ell)}}\la e_i, K(\w_k', \w_{\ell}')[1_S]e_{j}a_{i}a_{j}^*\ra\\
&=\sum_{k,\ell=1}^m\left\la \sum_{i\in\phi^{-1}(k)}e_{i}a_{i}^*, K(\w_k', \w_{\ell}')[1_S]\left(\sum_{j\in\phi^{-1}(\ell)}e_{j}a_{j}^*\right)\right\ra\\
&\;\;\;\;\;\;\;\;(\text{by $a_i, a_j\in S\subset Z(R)$})\\
&=\sum_{k,\ell=1}^m\la E_k, K(\w_k', \w_{\ell}')[1_S]E_{\ell}\ra\in R_+
\end{align*}
where $E_k:=\sum_{i\in\phi^{-1}(k)}e_{i}a_{i}^*$. 

The converse direction is trivial.
\end{proof}

The pull-back of a completely positive definite function is again completely positive definite.

\begin{prop}\label{prop:2-12}
Let $K:\Omega'\times \Omega'\rightarrow \cL_S(\A, \cL_R^a(E))$ be a completely positive definite function. 
For a set $\Omega$ and a map $\phi:\Omega\rightarrow \Omega'$, we define a function $K_{\phi}:\Omega\times \Omega\rightarrow \cL_S(\A, \cL_R^a(E))$ by $K_{\phi}(\w, \w')[a]:=K(\phi(\w), \phi(\w'))[a]$. Then, $K_{\phi}$ is completely positive definite.
\end{prop}

\begin{proof}
For any $n\in\mathbb{N}$, $\w_1,\ldots,\w_n\in\Omega$, $a_1,\ldots, a_n\in \A$ and $e_1,\ldots, e_n\in E$, we have 
\begin{align*}
&\sum_{i,j=1}^n\la e_i,K_{\phi}(\w_i, \w_j)[a_ia_j^*]e_j\ra_{E}=\sum_{i,j=1}^n\la e_i, K(\phi(\w_i), \phi(\w_j))[a_ia_j^*]e_j\ra\in R_+\\
&\;\;\;\;(\text{because $K$ is completely positive definite}).
\end{align*}
\end{proof}

\begin{defn}\label{def:2-6}
A function $K:\Omega\times \Omega\rightarrow \cL_S(\A, \cL_R^a(E))$ is called an {\bf hermitian kernel} if 
\[
\la  K(\w', \w)[a^*]e,e'\ra=\la e, K(\w, \w')[a]e'\ra
\]
holds for all $\w, \w'\in\Omega$, $a\in \A$ and $e,e'\in E$.
\end{defn}

\begin{thm}\label{thm:2-2-0}
Let $E$ be a pre-Hilbert $R$-module. For an hermitian kernel $K:\Omega\times\Omega\rightarrow \cL_S(\A, \cL_R^a(E))$, the following conditions are equivalent:
\begin{enumerate}
\item $K$ is completely positive definite.

\item 
For any $\w'\in\Omega$ and $a'\in \A$, we define $k_{\w', a'}:\Omega\times \A\rightarrow \cL_R^a(E)$ as
\[
k_{\w', a'}(\w,a):=K(\w, \w')[aa'^*].
\]
Then
\[
H:=\mathrm{span}\{k_{\w', a'}(\cdot, \cdot)e' \cdot r\;|\;\w'\in\Omega, a'\in \A, e'\in E, r\in R
\}
\]
is a pre-Hilbert $R$-module consisting of $E$-valued functions on $\Omega\times \A$ 
satisfying
\begin{itemize}
\item For any $f\in H$, $f(\omega,\cdot):\A\rightarrow E$ is an $S$-linear mapping.
\item 
For any $\w'\in\Omega$ and $a'\in \A$, 
\[
\la k_{\w', a'}(\cdot, \cdot)e', f\ra_H=\la e', f(\w', a')\ra_{E}
\]
for all $e'\in E$ and $f\in H$.
\item Setting 
\[
(\pi(a')f)(\w, a)=f(\w, aa'), 
\] 
$\pi$ is a unital $^{\ast}$-homomorphism from $\A$ to $\cL_R^a(H)$. 
In particular, 
\[
\pi(a)(k_{\w', a'}(\cdot, \cdot)e')=k_{\w', a'a^*}(\cdot, \cdot)e'. 
\]
\end{itemize}

\item $K$ has a Kolmogorov decomposition in the following sense: There exist a pre-Hilbert $R$-module $H$ together with a unital $^{\ast}$-homomorphism $\pi:\A\rightarrow \cL_R^a(H)$ and a function $G:\Omega\rightarrow \cL_R^a(H, E)$ such that 
\[
K(\w, \w')[a]= G(\w)\pi(a)G(\w')^*.
\]
\end{enumerate}
\end{thm}

\begin{proof}
For simplicity, the vector $k_{\w', a'}(\cdot, \cdot)e'$ is always denoted by $k_{\w', a'}e'$. 
Suppose condition (i) holds. 
Since $K$ is completely positive definite, the function $k:(\Omega\times \A)\times (\Omega\times \A)\rightarrow \cL_R^a(E)$ defined by 
\[
k((\w, a), (\w',a')):=K(\w, \w')[aa'^*]
\]
is positive definite in the sense of definition \ref{defn:1-3}.
Since $K$ is hermitian, we have
\begin{align*}
\la k((\w', a'), (\w, a))e, e'\ra_E
&=\la K(\w', \w)[a'a^*]e,e'\ra_E\\
&=\la e, K(\w, \w')[aa'^*]e'\ra_E\;\;\;\;(\text{because $K$ is hermitian})\\
&=\la e, k((\w, a), (\w', a'))e'\ra_E.
\end{align*}
Hence, $k$ is hermitian in the sense of Definition \ref{defn:1-4}.
Then, Theorem \ref{thm:1-1} 
can be applied to this $k$.  
Let $H$ denote the pre-Hilbert $R$-module obtained by this manner. 
In what follows, we will write $k_{(\w,a)}=k_{\w,a}$.
For any $\w, \w'\in\Omega$, $a, a', b\in\A$, $r, s\in S$, we have
\begin{align*}
k_{\w', a'}(\w, ar+bs)
&=K(\w, \w')[(ar+bs)a'^*]\\
&=K(\w, \w')[aa'^{*}r+ba'^{*}s]\;\;\;\;(\text{by (\ref{eq:2-1})})\\
&=K(\w, \w')[aa'^{*}]r
+K(\w,\w')[ba'^{*}]s\\
&=k_{\w', a'}(\w, a)r
+k_{\w', a'}(\w, b)s.
\end{align*}
Hence $k_{\w',a'}(\w,\cdot)$ is $S$-linear.
By the definition of $H$ and equation (2.1), 
for any $f\in H$, $f(\w,\cdot)$ is $S$-linear, which 
implies that $\pi$ defined as 
\[
(\pi(a')f)(\w,a)=f(\w,aa')
\]
is $S$-linear in $a'$. Each $\pi(c)$ is pointwise right $R$-linear and preserves $H$, since
\[
 (\pi(c)k_{\w',a'}e')(\w,b)=K(\w,\w')[bc\,a'^*]e'=(k_{\w',a'c^*}e')(\w,b).
\]
Also $\pi(1_{\A})=I_H$.
We prove that 
$\pi$ is 
multiplicative, adjointable, and $\pi(a)^{\ast}=\pi(a^{\ast})$. 
Indeed, setting 
\[
g(\w,a)=f(\w,ac)=(\pi(c)f)(\w,a),
\] 
we have that 
\[
(\pi(b)(\pi(c)f))(\w,a)
=(\pi(b)g)(\w,a)
=g(\w,ab)=f(\w,abc)=(\pi(bc)f)(\w,a).
\]
Hence, $\pi$ is multiplicative. 
Moreover, since 
\[
\la k_{\w', a'}e', \pi(a)f\ra_H
=\la e', f(\w', a'a)\ra_{E}
=\la k_{\w', a'a}e', f\ra_{H},
\]
the adjoint identity holds on kernel sections with $k_{\w',a'a}e'$ in the first argument. Since
\begin{align*}
(\pi(a^*)k_{\w', a'}e')(\w,b)
&=k_{\w', a'}(\w,ba^*)e'\\
&=K(\w, \w')[ba^*a'^*]e'\\
&=K(\w, \w')[b(a'a)^*]e'\\
&=k_{\w', a'a}(\w,b)e',
\end{align*}
the adjoint identity extends by sesquilinearity to their span $H$, and $\pi(a)^{\ast}=\pi(a^{\ast})$. 
Thus we have (ii). 

Suppose condition (ii) holds.
We define a function $G:\Omega\rightarrow\cL_R^a(H,E)$ by
\[
G(\w)f:=f(\w,1_{\A}).
\]
Then, we have that
\[
\la e, G(\w)f \ra_E=\la e,f(\w,1_{\A}) \ra_E
=\la k_{\w,1_{\A}}e,f \ra_H. 
\]
Hence, $G(\w)$ is adjointable and $G(\w)^*
e=k_{\w, 1_{\A}}e$.
Moreover, we have
\begin{align*}
G(\w)\pi(a)G(\w')^*e
&=G(\w)\pi(a)k_{\w', 1_{\A}}e\\
&=G(\w)k_{\w', a^*}e\\
&=k_{\w', a^*}(\w, 1_{\A})e\\
&=K(\w, \w')[a]e.
\end{align*}
This concludes that $K$ has a Kolmogorov decomposition.

Suppose condition (iii) holds. Since $\pi$ is $^{\ast}$-homomorphism, 
\begin{align*}
\sum_{i,j=1}^n\la e_i, K(\w_i,\w_j)[a_ia_j^*]e_j\ra_E&=\sum_{i,j=1}^n\la e_i, G(\w_i)\pi(a_ia_j^*)G(\w_j)^*e_j\ra_E\\
&=\sum_{i,j=1}^n\la \pi(a_i)^*G(\w_i)^*e_i, \pi(a_j)^*G(\w_j)^*e_j\ra_H\in R_+.
\end{align*}
Therefore, $K$ is completely positive definite.
\end{proof}


\section{Reproducing kernel C*-modules}\label{sec:cstar}
The symbol $\cL_{\B}^a(\E)$ denotes the space of adjointable $\B$-linear mappings on $\E$, 
which will be written as $\cL^a(\E)$ by virtue of Proposition \ref{prop:1-2}. 
Let $\A$ be a unital $^{\ast}$-algebra over $\bC$ and $\E$ be a pre-Hilbert module over a unital pre-C*-algebra $\B$. 
Furthermore, $\cL(\A, \cL^a(\E))$ denotes the space of all $\bC$-linear maps from $\A$ into $\cL^a(\E)$. 
In this subsection, we equip $\B$ with the positive structure $\B_+$, the set of all positive elements in $\B$, as a positive structure on $\B$. We write $a\ge 0$ whenever $a\in \B_+$. We focus on completely positive definite kernels taking values in $\cL(\A, \cL^a(\E))$.
Here Cauchy--Schwarz implies that $\langle v,v\rangle=0$ forces $\langle u,v\rangle=0$ for every $u$. Thus the non-degeneracy condition of Section~\ref{sec:kernels} gives the usual norm $\|v\|=\|\langle v,v\rangle\|^{1/2}$.


\begin{prop}\label{rem:1-2}
Every completely positive definite function $K:\Omega\times\Omega\rightarrow\cL(\A, \cL^a(\E))$ is hermitian. 
\end{prop}

\begin{proof}
For any $\w, \w'\in\Omega$ and $a\in\A$, we set a sesquilinear form $\vp:\E^2\times\E^2\rightarrow \B$ by
\[
\vp\left(
\begin{bmatrix}
e_1'\\
e_2'
\end{bmatrix},
\begin{bmatrix}
e_1\\
e_2
\end{bmatrix}
\right):=\left\la
\begin{bmatrix}
e_1'\\
e_2'
\end{bmatrix},
\begin{bmatrix}
K(\w', \w')[a^*a]& K(\w', \w)[a^*\cdot 1_{\A}]\\
K(\w, \w')[1_{\A}\cdot a]& K(\w, \w)[1_{\A}] 
\end{bmatrix}
\begin{bmatrix}
e_1\\
e_2
\end{bmatrix}
\right\ra_{\E^2}.
\]
Since $K$ is completely positive definite, 
$\vp( \bx,\bx)\ge 0$
for any $\bx\in \E^2$.
Hence we have 
$\vp(\bx,\bx
)=\vp(\bx,\bx)^*$.
Therefore, $\vp(\bx+\by,\bx+\by)$ and $\vp(\bx+i\by, \bx+i\by)$ are self-adjoint for every $\bx,\by\in\E^2$. Since $\vp$ is a sesquilinear form, we can check that $\vp(\bx,\by)+\vp(\by,\bx)$ and $i\vp(\bx,\by)-i\vp(\by,\bx)$ are self-adjoint. 
Therefore, we have $\vp(\bx,\by)+\vp(\by,\bx)=\vp(\bx,\by)^*+\vp(\by,\bx)^*$ and $i(\vp(\bx,\by)-\vp(\by,\bx))=i(-\vp(\bx,\by)^*+\vp(\by,\bx)^*)$, and hence we obtain $\vp(\bx,\by)^*=\vp(\by,\bx)$ for every $\bx,\by\in\E^2$. In particular, we have
\[
\vp\left(
\begin{bmatrix}
0\\
e'
\end{bmatrix},
\begin{bmatrix}
e\\
0
\end{bmatrix}
\right)^*=\vp\left(
\begin{bmatrix}
e\\
0
\end{bmatrix},
\begin{bmatrix}
0\\
e'
\end{bmatrix}
\right),
\]
and hence we get
\[
\la K(\w, \w')[a]e, e'\ra=\la e, K(\w', \w)[a^*]e'\ra.
\]
\end{proof}


Proposition~\ref{rem:1-2} and Theorem~\ref{thm:2-2-0} give the following equivalence.

\begin{thm}\label{thm:2-2}
For a function $K:\Omega\times\Omega\rightarrow \cL(\A, \cL^a(\E))$, the following conditions are equivalent:
\begin{enumerate}
\item $K$ is completely positive definite.

\item 
For any $\w'\in\Omega$ and $a'\in \A$, we define $k_{\w', a'}:\Omega\times \A\rightarrow \cL^a(\E)$ as
\[
k_{\w', a'}(\w,a):=K(\w, \w')[aa'^*].
\]
Then 
\[
\cH:=\mathrm{span}\{k_{\w', a'}(\cdot, \cdot)e' \cdot b\;|\;\w'\in\Omega, a'\in \A, e'\in \E, b\in \B
\}
\]
is
a pre-Hilbert $\B$-module consisting of $\E$-valued functions on $\Omega\times \A$ satisfying 
\begin{itemize}
\item For any $\bof\in \cH$, $\bof(\omega,\cdot):\A\rightarrow \E$ is a $\bC$-linear mapping.
\item For any $\w'\in\Omega$ and $a'\in \A$, 
\[
\la k_{\w', a'}(\cdot, \cdot)e', \bof\ra_{\cH}=\la e', \bof(\w', a')\ra_{\E}
\]
for all $e'\in \E$ and $\bof\in \cH$.

\item Setting 
\[
(\pi(a')\bof )(\w, a)=\bof (\w, aa'),
\] 
$\pi$ is a unital $^{\ast}$-homomorphism from $\A$ to $\cL^a(\cH)$. 
In particular, 
\[
\pi(a)(k_{\w', a'}(\cdot, \cdot)e')=k_{\w', a'a^*}(\cdot, \cdot)e'. 
\]


\end{itemize}

\item $K$ has a Kolmogorov decomposition in the following sense: 
There exist a pre-Hilbert $\B$-module $\cH$ together with a unital $^{\ast}$-homomorphism $\pi:\A\rightarrow \cL^a(\cH)$ and a function $G:\Omega\rightarrow \cL^a(\cH, \E)$ such that 
\[
K(\w, \w')[a]= G(\w)\pi(a)G(\w')^*.
\]
\end{enumerate}
\end{thm}

\begin{rem}\upshape
If $\A$ is a unital C*-algebra, then the representation in
Theorem~\ref{thm:2-2}(ii) takes values in $B^a(\cH)$ and is contractive.
Indeed, for $a\in\A$ put $d=(\|a\|^2 1_{\A}-a^*a)^{1/2}$. For $h\in\cH$,
\[
\|a\|^2\langle h,h\rangle-\langle\pi(a)h,\pi(a)h\rangle
=\langle\pi(d)h,\pi(d)h\rangle\ge0.
\]
It follows that $\|\pi(a)h\|\le\|a\|\,\|h\|$; see also \cite[Appendix A.7]{Ske}.
\end{rem}

\begin{rem}\upshape
Condition (ii) holds in the above theorem if and only if there exist a pre-Hilbert $\B$-module $\cH$ of $\cL(\A, \E)$-valued functions on $\Omega$ together with a unital $^{\ast}$-homomorphism $\pi:\A\rightarrow\cL^a(\cH)$ such that:
\begin{itemize}
\item The right action is defined by
\[
(\bof b)(\w)[a]:=\bof(\w)[a]b.
\]

\item For any $\w'\in\Omega$ and $a'\in\A$, the function $k_{\w', a'}:\Omega\rightarrow\cL(\A, \cL^a(\E))$ given by
\[
k_{\w', a'}(\w)[a]=K(\w, \w')[aa'^*]
\]
satisfies $k_{\w', a'}(\cdot)[\cdot]e'\in \cH$ and
\[
\la k_{\w', a'}(\cdot)[\cdot]e', \bof\ra_{\cH}=\la e', \bof(\w')[a']\ra_{\E}.
\]
for all $e'\in\E$ and $\bof\in \cH$.

\item $\pi$ is defined by $(\pi(a')\bof)(\w)[a]=\bof(\w)[aa']$, and one verifies that $\pi(a)(k_{\w', a'}(\cdot)[\cdot]e')=k_{\w', a'a^*}(\cdot)[\cdot]e'$ holds.

\item $\mathcal{H}=\mathrm{span}\{\pi(a)k_{\w', a'}(\cdot)[\cdot]e'\cdot b\;|\;a, a'\in \A, \w'\in\Omega, e'\in\E, b\in\B\}$.
\end{itemize}
\end{rem}

\begin{rem}\upshape
For a pre-Hilbert module $\E$, $B^a(\E)$ denotes the pre-C*-algebra of bounded adjointable operators on $\E$. 
A kernel $K:\Omega\times\Omega\rightarrow \cL(\A, B^a(\E))$
is completely positive definite in the sense of Definition~\ref{defn:1-5}
if and only if
\begin{equation}\label{eq:1-1}
\sum_{i,j=1}^nb_i^*K(\w_i,\w_j)[a_ia_j^*]b_j\ge 0
\end{equation}
in $B^a(\E)$ for all choices of finitely many $\w_i\in\Omega$, $a_i\in\A$ and $b_i\in B^a(\E)$. 
When $\A$ is a pre-C*-algebra and each map
$K(\w,\w'):\A\to B^a(\E)$ is bounded, this criterion agrees
with Skeide's definition of complete positive definiteness
\cite[Definition~5.2.2]{Ske}.
To verify this, we regard $B^a(\E)$ as a pre-Hilbert $B^a(\E)$-module with inner product $\langle b, b'\rangle:=b^*b'$ and we have $B^a(B^a(\E))=B^a(\E)$ via the identification $B^a(B^a(\E))\ni A\mapsto A1_{B^a(\E)}\in B^a(\E)$. 
Then, $[K(\w_i,\w_j)[a_ia_j^*]]_{i,j=1}^n$ is a bounded adjointable operator on a pre-Hilbert $B^a(\E)$-module $B^a(\E)^n$ with inner product
\[
\left\la
\begin{bmatrix}
b_1\\
\vdots\\
b_n
\end{bmatrix},
\begin{bmatrix}
b_1'\\
\vdots\\
b_n'
\end{bmatrix}
\right\ra_{B^a(\E)^n}:=\sum_{i=1}^n b_i^*b_i'.
\]
Thus, \cite[Lemma 1.5.2]{Ske} implies that (\ref{eq:1-1}) holds if and only if 
\[
[K(\w_i,\w_j)[a_ia_j^*]]_{i,j=1}^n\ge 0
\]
in $B^a(B^a(\E)^n)$. 
Furthermore, \cite[Example 1.4.10]{Ske} yields the canonical identifications  $B^a(B^a(\E)^n)=M_n(B^a(B^a(\E)))=M_n(B^a(\E))$.
By \cite[Example 1.4.10]{Ske} again, we have $M_n(B^a(\E))=B^a(\E^n)$. Therefore, \cite[Lemma 1.5.2]{Ske} implies that $[K(\w_i,\w_j)[a_ia_j^*]]_{i,j=1}^n\ge 0$ in $B^a(B^a(\E)^n)$ (equivalently, in $M_n(B^a(\E))$) if and only if $K$ is completely positive definite in the sense of Definition \ref{defn:1-5}.
\end{rem}

For unital C*-algebras $\A$ and $\B$ and $\E=\B$, evaluation at the unit identifies $B^a(\B)$ with $\B$. Completing the module in Theorem~\ref{thm:2-2} gives the realization in \cite[Theorem~3.5]{BBFH}. For $\B=\bC$ and $\E$ a Hilbert space, the same construction yields \cite[Theorem~3.6]{BBFH}. In both cases the kernel sections are bounded, since $\|k_{\w,a}e\|^2\le\|K(\w,\w)[aa^*]\|\,\|e\|^2$; their adjoints, the evaluation maps, therefore extend to the completion. When $\A=\bC$ and $\E=\B$ we recover the kernels of \cite[Section~2.5]{HIIKKK}. For $\A=\bC$ and $\E$ a Hilbert module over a unital C*-algebra, completion gives the realization of \cite[Theorem~3.1]{Mos}.


\section{Interior tensor product and Schur product of kernels}\label{sec:products}

For scalar-valued positive definite functions $K:\Omega_1\times \Omega_1\rightarrow\bC$ and $L:\Omega_2\times\Omega_2\rightarrow \bC$, $L\otimes K ((z, \w), (z', \w')):= L(z,z')K(\w, \w')$ is positive definite on $(\Omega_2\times\Omega_1)\times (\Omega_2\times\Omega_1)$ \cite[Theorem 5.11]{PR}. 
Moreover, for two scalar-valued positive definite functions $K, L:\Omega\times\Omega\rightarrow\bC$, their Schur product $L(\w,\w')K(\w,\w')$ is again positive definite \cite[Theorem 5.16]{PR}. 
However, if $K$ and $L$ are operator-valued positive definite functions, then $L(\w,\w')K(\w,\w')$ is no longer positive definite in general. 

\begin{ex}
\upshape
We denote the unital C*-algebra of all $2\times 2$ matrices by $M_2$. 
Let $\Omega:=\{1, 2\}$. We define functions $K, L:\Omega\times\Omega\rightarrow M_2$ by 
\begin{align*}
\begin{bmatrix}
K(1,1)& K(1,2)\\
K(2,1)& K(2,2)
\end{bmatrix}
&=
\begin{bmatrix}
\begin{bmatrix}
2&1\\
1&1
\end{bmatrix}&
\begin{bmatrix}
1&0\\
1&0
\end{bmatrix}\\
\begin{bmatrix}
1&1\\
0&0
\end{bmatrix}&
\begin{bmatrix}
2&1\\
1&2
\end{bmatrix}
\end{bmatrix},\\
\begin{bmatrix}
L(1,1)& L(1,2)\\
L(2,1)& L(2,2)
\end{bmatrix}
&=
\begin{bmatrix}
\begin{bmatrix}
1&1\\
1&2
\end{bmatrix}
&
\begin{bmatrix}
1&0\\
1&0
\end{bmatrix}\\
\begin{bmatrix}
1&1\\
0&0
\end{bmatrix}&
\begin{bmatrix}
2&1\\
1&2
\end{bmatrix}
\end{bmatrix}.
\end{align*}
We notice that $4\times 4$-matrices $
\begin{bmatrix}
K(1,1)&K(1,2)\\
K(2,1)&K(2,2)
\end{bmatrix}
$ and $
\begin{bmatrix}
L(1,1)&L(1,2)\\
L(2,1)&L(2,2)
\end{bmatrix}
$ are positive definite because all their leading principal minors are positive. 
Recall that for a pre-Hilbert module $\E$, $B^a(\E)$ denotes the pre-C*-algebra of bounded adjointable operators on $\E$.
Since $\cL(\bC, B^a(\bC^2))=M_2$ holds via the identification $\cL(\bC, B^a(\bC^2))\ni A\mapsto A1_{\bC}\in M_2$, we may regard $K$ and $L$ as $\cL(\bC, B^a(\bC^2))$-valued functions.
Then, for any $e_1, e_2\in\bC^2$, we have
\begin{align*}
\sum_{i,j=1}^2\la e_i, K(i, j)[1_{\bC}] e_j\ra_{\bC^2}&=\left\la
\begin{bmatrix}
e_1\\
e_2
\end{bmatrix},
\begin{bmatrix}
K(1,1)&K(1,2)\\
K(2,1)&K(2,2)
\end{bmatrix}
\begin{bmatrix}
e_1\\
e_2
\end{bmatrix}\right\ra_{\bC^4}\ge 0.
\end{align*}
Grouping vectors with the same index gives the positivity test for any finite family in $\Omega$. Proposition~\ref{prop:2-11} therefore gives complete positive definiteness of $K$, and the same argument applies to $L$.
However, the block matrix
\[
\begin{bmatrix}
L(1,1)K(1,1)&L(1,2)K(1,2)\\
L(2,1)K(2,1)&L(2,2)K(2,2)
\end{bmatrix}=
\begin{bmatrix}
\begin{bmatrix}
3&2\\
4&3
\end{bmatrix}&
\begin{bmatrix}
1&0\\
1&0
\end{bmatrix}\\
\begin{bmatrix}
1&1\\
0&0
\end{bmatrix}&
\begin{bmatrix}
5&4\\
4&5
\end{bmatrix}
\end{bmatrix}
\]
has a non-hermitian diagonal block, so the entrywise product fails the positivity test.
\end{ex}

We note that Krishna \cite[Theorem 2.2]{Kri} proved that the Schur product of positive definite functions taking values in a commutative unital C*-algebra is positive definite (see also Remark \ref{rem:4-5}).
Barreto, Bhat, Liebscher and Skeide proved that entrywise composition preserves complete positive definiteness for map-valued kernels between C*-algebras \cite[Theorem 3.4.2]{BBLS}. We slightly extend it as follows. 

Let $\A$ be a unital $^{\ast}$-algebra over $\bC$, let $\B_1$ be a unital C*-algebra, let $\B_2$ be a unital pre-C*-algebra and let $\E$ be a pre-Hilbert $\B_2$-module. We consider two completely positive definite functions $K:\Omega_1\times \Omega_1\rightarrow \cL(\A, \B_1)$ and $L:\Omega_2\times\Omega_2\rightarrow \cL(\B_1, \cL^a(\E))$.
Recall that we may regard $\B_1$ as a pre-Hilbert $\B_1$-module with inner product $\la b, b'\ra=b^*b'$.
Note that $B^a(\B_1)=\B_1$ via the identification $A\mapsto A1_{\B_1}$. 
We define the {\bf interior tensor product} $L\odot K:(\Omega_2\times\Omega_1)\times (\Omega_2\times \Omega_1)\rightarrow \cL(\A, \cL^a(\E))$ by
\[
L\odot K((z, \w), (z', \w'))[a]:=L(z, z')\bigl[K(\w,\w')[a]\bigr].
\]
Using an argument similar to that in the proof of \cite[Theorem 3.4.2]{BBLS}, we obtain the following result:

\begin{thm}\label{thm:4-1}
If $K:\Omega_1\times \Omega_1\rightarrow \cL(\A, \B_1)$ and $L:\Omega_2\times \Omega_2\rightarrow \cL(\B_1, \cL^a(\E))$
 are completely positive definite, then so is $L\odot K$.
\end{thm}

\begin{proof}
By Theorem \ref{thm:2-2}, there exists a pre-Hilbert $\B_1$-module $\cH_K$ consisting of $\B_1$-valued functions on $\Omega_1\times \A$ such that for any $\w'\in\Omega_1$ and $a'\in \A$, the function $k_{\w', a'}:\Omega_1\times \A\rightarrow \B_1$ given by
\[
k_{\w', a'}(\w,a):=K(\w, \w')[aa'^*]
\]
satisfies $k_{\w', a'}(\cdot, \cdot)b'\in \cH_K$ and 
\[
\la k_{\w, a}(\cdot, \cdot)b, k_{\w', a'}(\cdot, \cdot)b'\ra_{\cH_K}=\la b, K(\w, \w')[aa'^*]b'\ra_{\B_1}
\]
for all $b, b'\in \B_1$ and $a, a'\in\A$.
We abbreviate $k_{\w', a'}(\cdot,\cdot)b'$ to $k_{\w',a'}b'$.
By Theorem \ref{thm:2-2} again, there exist a pre-Hilbert $\B_2$-module $\cH_L$ consisting of $\E$-valued functions on $\Omega_2\times \B_1$ and a unital $^{\ast}$-homomorphism $\pi:\B_1\rightarrow B^a(\cH_L)$, contractive by the estimate following Theorem~\ref{thm:2-2}, such that for any $z'\in\Omega_2$ and $b'\in \B_1$, the function $\ell_{z', b'}:\Omega_2\times \B_1\rightarrow \cL^a(\E)$ given by
\[
\ell_{z', b'}(z,b):=L(z, z')[bb'^*]
\]
satisfies $\ell_{z', b'}e'\in \cH_L$ and 
\[
\la \ell_{z, b}e, \ell_{z', b'}e'\ra_{\cH_L}=\la e, L(z, z')[bb'^*]e'\ra_{\E}
\]
for all $e, e'\in \E$ and $b, b'\in\B_1$. Moreover, we have $\pi(b)(\ell_{z', b'}e')=\ell_{z', b'b^*}e'$. Thus, for any $\w, \w'\in \Omega_1$, $z,z'\in\Omega_2$, $a, a'\in\A$ and $e, e'\in\E$, we have
\begin{align*}
&\la e, L\odot K((z, \w), (z', \w'))[aa'^*]e'\ra=\la e, L(z, z')\bigl[K(\w,\w')[aa'^*]\bigr]e'\ra\\
&=\la e, (L(z, z')[1_{\B_1}\cdot (K(\w', \w)[a'a^*])^*])e'\ra\;\;\;\;(\text{because $K$ is hermitian})\\
&=\left\la \ell_{z, 1_{\B_1}}e, \ell_{z', K(\w', \w)[a'a^*]}e'\right\ra_{\cH_L}\\
&=\left\la \ell_{z, 1_{\B_1}}e, \pi(K(\w', \w)[a'a^*]^*)\left(\ell_{z', 1_{\B_1}}e'\right)\right\ra_{\cH_L}\\
&=\left\la \ell_{z, 1_{\B_1}}e, \pi(K(\w, \w')[aa'^*])\left(\ell_{z', 1_{\B_1}}e'\right)\right\ra_{\cH_L}\;\;\;\;(\text{because $K$ is hermitian})\\
&=\left\la \ell_{z, 1_{\B_1}}e, \pi\left(\left\la k_{\w, a}1_{\B_1}, k_{\w', a'}1_{\B_1}\right\ra_{\cH_K}\right)\left(\ell_{z', 1_{\B_1}}e'\right)\right\ra_{\cH_L}.
\end{align*}
Since $\B_1$ is a unital C*-algebra, $\la f\otimes g, f'\otimes g'\ra_{\cH_K\otimes \cH_L}:=\la g, \pi(\la f, f'\ra_{\cH_K})g'\ra_{\cH_L}$ gives a positive semidefinite $\B_2$-valued sesquilinear form on the algebraic tensor product $\cH_K\otimes \cH_L$ (see \cite[Section 4.2]{Ske}). Therefore, we obtain
\begin{align*}
&\la e, L\odot K((z, \w), (z', \w'))[aa'^*]e'\ra\\
&=\left\la \ell_{z, 1_{\B_1}}e, \pi\left(\left\la k_{\w, a}1_{\B_1}, k_{\w', a'}1_{\B_1}\right\ra_{\cH_K}\right)\left(\ell_{z', 1_{\B_1}}e'\right)\right\ra_{\cH_L}\\
&=\left\la k_{\w, a}1_{\B_1}\otimes \ell_{z, 1_{\B_1}}e, k_{\w', a'}1_{\B_1}\otimes \ell_{z', 1_{\B_1}}e'\right\ra_{\cH_K\otimes \cH_L}.
\end{align*}
Summing this identity over any finite family gives the inner product of
$\sum_i k_{\w_i,a_i}1_{\B_1}\otimes\ell_{z_i,1_{\B_1}} e_i$ with itself.
This proves complete positive definiteness.
\end{proof}

\begin{cor}\label{cor:4-1}
Suppose that $\A$, $\B_1$, $\B_2$ and $\E$ are the same as those in Theorem \ref{thm:4-1}. Let $K:\Omega\times \Omega\rightarrow \cL(\A, \B_1)$ and $L:\Omega\times \Omega\rightarrow \cL(\B_1, \cL^a(\E))$ be completely positive definite. Then, the {\bf Schur product} $L\circ K:\Omega\times\Omega\rightarrow \cL(\A, \cL^a(\E))$ defined by $L\circ K(\w, \w')[a]:=L(\w, \w')\bigl[K(\w, \w')[a]\bigr]$ is completely positive definite.
\end{cor}

\begin{proof}
By Theorem \ref{thm:4-1}, $L\odot K:(\Omega\times \Omega)\times (\Omega\times \Omega)\rightarrow \cL(\A, \cL^a(\E))$ is completely positive definite. 
Define a map $\Delta:\Omega\rightarrow\Omega\times\Omega$ by $\Delta(\w):=(\w, \w)$. Then, the pull-back of $L\odot K$ by $\Delta$ is $L\circ K$. Therefore, Proposition \ref{prop:2-12} tells us that $L\circ K$ is completely positive definite.
\end{proof}

\begin{rem}\label{rem:4-5}
\upshape
We note that Corollary \ref{cor:4-1} (or \cite[Theorem 3.4.2]{BBLS}) contains \cite[Theorem 2.2]{Kri} as a special case. Let $\B$ be a unital C*-algebra, which is a pre-Hilbert $\B$-module with inner product $\la b, b'\ra=b^*b'$.  
Let $M_n(\B)$ denote the unital C*-algebra of all $n\times n$ matrices over $\B$. It is well-known that an $A=[a_{i,j}]_{i,j=1}^n\in M_n(\mathcal{B})$ is positive in $M_n(\mathcal{B})$ if and only if 
\[
\sum_{i,j=1}^n b_i^*a_{i,j}b_j
\]
is a positive element in $\mathcal{B}$ for any $b_1,\ldots, b_n\in\mathcal{B}$ (see \cite[Lemma 28.4]{Roe} or \cite[Example 1.4.10 and Lemma 1.5.2]{Ske}). 
Since $B^a(\B)=\B$ and $\cL(\bC, B^a(\B))=B^a(\B)$ hold under identifications $B^a(\B)\ni T\mapsto T1_{\B}\in \B$ and $\cL(\bC, B^a(\B))\ni T'\mapsto T'1_{\bC}\in B^a(\B)$ respectively, we may regard an $A=[a_{i,j}]_{i,j=1}^n\in M_n(Z(\B))$ as a function $K_A:\{1,\ldots, n\}\times \{1,\ldots, n\}\rightarrow \cL(\bC, Z(\B))\subset \cL(\bC, B^a(\B))$ defined by $K_A(i,j)[1_{\bC}]:=a_{i,j}$. 
Here, recall that $Z(\B)$ is the center of $\B$.
By Proposition \ref{prop:2-11}, $K_A$ is completely positive definite over $Z(\B)$ if and only if $A$ is positive in $M_n(Z(\B))$. 
Similarly, we may regard a $B=[b_{i,j}]_{i,j=1}^n\in M_n(\B)$ as a function $K_B:\{1,\ldots, n\}\times \{1,\ldots, n\}\rightarrow \cL_{Z(\B)}(Z(\B), B^a(\B))$ defined by $K_B(i,j)[a]b:=(b_{i,j}a)b$ for any $a\in Z(\B)$ and $b\in \B$. By Proposition \ref{prop:2-11} again, $B$ is positive in $M_n(\B)$ if and only if $K_B$ is completely positive definite. 
Therefore, Corollary \ref{cor:4-1} tells us that the Schur product $K_B\circ K_A:\{1,\ldots, n\}\times \{1,\ldots, n\}\rightarrow \cL (\bC, B^a(\B))$ is completely positive definite whenever $A$ and $B$ are positive.
Since $(K_B\circ K_A)(i,j)[1_{\bC}]=K_B(i,j)\bigl[K_A(i,j)[1_{\bC}]\bigr]=b_{i,j}a_{i,j}$, the matrix $[b_{i,j}a_{i,j}]_{i,j=1}^n$ is positive in $M_n(\B)$. In particular, if $\B$ is a commutative unital C*-algebra, then this fact recovers \cite[Theorem 2.2]{Kri}.
\end{rem}

\section{Naimark's dilation theorem on dagger categories}\label{sec:dilation}

We apply Theorem~\ref{thm:2-2-0} to the algebra of a dagger category
with finitely many objects. The resulting dilation theorem includes the
discrete-group case of Naimark's theorem~\cite[Theorem~4.8]{Pau}.
We begin by recalling the category algebra construction.

In the present paper, categories are always supposed to be small
. 
The set of all arrows in a category $\mathcal{C}$ is also denoted as $\mathcal{C}$. $|\mathcal{C}|$ denotes the set of all objects, which are identified with corresponding identity arrows in $\mathcal{C}$. 
The symbol $\mathcal{C}(C,C')$ denotes the set of all arrows from $C$ to $C'$.

\begin{defn}[Category Algebra]\label{defn:5-1}
Let $\mathcal{C}$ be a category and $R$ be a rig. 
An $R$-valued function $\alpha$ defined on $\mathcal{C}$ is said to be of backward (resp. forward) finite propagation if for any object $C$ there are at most finite number of arrows in the support of $\alpha$ whose codomain (resp. domain) is $C$.
The bi-module over $R$ consisting of all $R$-valued functions of backward (resp. forward) finite propagation together with the multiplication defined by
\[
({\alpha}' \alpha)(c'') = \sum_{\{(c',c)|\:c''=c'\circ c\}} {\alpha}'(c'){\alpha}(c), \:\: c,c',c''\in \mathcal{C}
\]
becomes an algebra over $R$ with unit $\epsilon$. Here $\epsilon$ is defined by
\[
\epsilon (c)=  \begin{cases}
            1 & (c \in |\mathcal{C}|) \\
            0 & (otherwise)
            \end{cases}.
\]
This bi-module is called the category algebra of backward (resp. forward) finite propagation and denoted by $R_{0}[\mathcal{C}]$ (resp. $^{0}R[\mathcal{C}]$) of $\mathcal{C}$ over $R$. 
The algebra $R[\mathcal{C}]$ over $R$ defined as the intersection 
$R_{0}[\mathcal{C}] \cap{^{0}R[\mathcal{C}]}$ is called the category algebra of finite propagation of $\mathcal{C}$ over $R$. 
\end{defn}


\begin{defn}[Indeterminates]
Let $R[\mathcal{C}]$ be a category algebra and $c\in \mathcal{C}$. The function $\iota^{c} \in \: R[\mathcal{C}]$ defined as
\[
\iota^{c}(c')=  \begin{cases}
            1 & (c'=c) \\
            0 & (otherwise)
            \end{cases}
\]
is called the indeterminate (See Example \ref{monoid algebra}) corresponding to $c$.
\end{defn}

If $R$ is a ring, the category algebra $R[\mathcal{C}]$ coincides with the algebra studied in \cite{MIT}.
If $|\C|$ is finite, we have $R_0[\C]={^{0}R[\mathcal{C}]}=R[\C]$. Moreover, we can prove that every element in $R[\C]$ admits a polynomial expression.

\begin{lem}[$\text{\cite[Theorem~2]{Sai}}$]\label{lem:3-1}
If $|\C|$ is finite, then 
\[
\alpha=\sum_{c\in\C}\alpha(c)\iota^c=\sum_{c\in\C}\iota^c \alpha(c)
\]
holds for every $\alpha\in R[\C]$.
\end{lem}

We use the following formula:

\begin{lem}[$\text{\cite[Theorem~1]{Sai}}$]\label{lem:5-4}
Let $c, c'\in \C$, $\iota^c, \iota^{c'}$ be the corresponding indeterminates. Then
\begin{align*}
\iota^{c'}\iota^c=
\begin{cases}
\iota^{c'\circ c} & (\dom(c')=\cod(c))\\
0 & (\text{otherwise)}.
\end{cases}
\end{align*}
\end{lem}

\begin{defn}[Involution on Category, $^{\dagger}$-Category]\label{involution on category}
Let $\mathcal{C}$ be a category. A covariant/contravariant endofunctor $(\cdot)^{\dagger}$ on $\mathcal{C}$ is said to be a covariant/contravariant involution on $\C$ when $(\cdot)^{\dagger} \circ (\cdot)^{\dagger}$ is equal to the identity functor on $\mathcal{C}$. A category with contravariant involution which is identity on objects is called a $^{\dagger}$-category.
\end{defn}

Let $R$ be a *-rig equipped with a contravariant involution $(\cdot)^*$ and let $R_+\subset R$ be a positive structure.
We note that $R[\C]$ is a $^{\ast}$-algebra with a contravariant involution 
\[
\alpha^*(c):=\alpha(c^{\dagger})^*
\]
when $\C$ is a $\dagger$-category. In particular, 
\[
(\iota^c)^*=\iota^{c^{\dagger}}
\]
for all $c\in\C$.

Let us take some examples of category algebras.

\begin{ex}[Function Algebra]
Let $\mathcal{C}$ be a set as discrete category, i.e., a category whose arrows are all identities. Then $R[\mathcal{C}]$ is nothing but the $R$-valued function algebra 
on $|\mathcal{C}|$, where the operations are defined pointwise. 
\end{ex}

When $R$ is commutative, the function algebra is also commutative. On the other hand, a category algebra is in general noncommutative even if the $R$ is commutative. In this sense, category algebras can be considered as generalized (noncommutative) function algebras.

As we have noted, category algebras can also be considered as generalized polynomial algebras: 

\begin{ex}[Monoid Algebra]\label{monoid algebra}
Let $\mathcal{C}$ be a monoid, i.e., a category with only one object. Then $R[\mathcal{C}]$ is the monoid algebra of $\mathcal{C}$. For example, in the case of  $\mathcal{C}=\mathbb{N}$ as additive monoid, $R[\mathcal{C}]$ is the polynomial algebra over $R$.
\end{ex}

As special cases of Example \ref{monoid algebra}, we have group algebras.

\begin{ex}[Group Algebra]\label{group algebra}
Let $\mathcal{C}$ be a group, i.e., a monoid whose arrows are all invertible. This is a $\dagger$-category with a contravariant endofunctor $g^{\dagger}:=g^{-1}$. Then $R[\mathcal{C}]$ coincides with the group algebra of $\mathcal{C}$. For example, in the case of  $\mathcal{C}=\mathbb{Z}$, $R[\mathcal{C}]$ is the Laurent polynomial algebra over $R$.
\end{ex}

By another generalization of Example \ref{group algebra} other than Example \ref{monoid algebra}, we have groupoid algebras.

\begin{ex}[Groupoid Algebra]\label{groupoid algebra}
Let $\mathcal{C}$ be a groupoid, i.e., a category whose arrows are all invertible. This is a $\dagger$-category. When $|\mathcal{C}|$ is finite,   $R[\mathcal{C}]$ is nothing but the groupoid algebra of $\mathcal{C}$. Otherwise 
$R[\mathcal{C}]$ is a unital extension of the groupoid algebra in conventional sense which is nonunital. 
\end{ex}

As special cases of the the Example \ref{groupoid algebra} we have matrix algebras:

\begin{ex}[Matrix Algebra]\label{adjacency algebra}Let $\mathcal{C}$ be an indiscrete category, i.e., a category such that for every pair of objects $C,C'$ there is exactly one arrow from $C$ to $C'$. Suppose that the cardinal of $|\mathcal{C}|$ is finite and denote it as $n$. Then $R[\mathcal{C}]$ is isomorphic to the matrix algebra $M_n(R)$. 
\end{ex}

\begin{ex}[Path Algebra]\label{path algebra}
Let $\mathcal{C}$ be the free category of a quiver $Q$. $R[\mathcal{C}]$ coincides with the notion of path algebra when the quiver $Q$ has finite number of vertices. Otherwise the former includes the latter as a subalgebra. 
\end{ex}


\begin{defn}
Let $S\subset R$ be a $^{\ast}$-subrig and $\C$ be a small $\dagger$-category.
A function $\phi:\C\rightarrow R$ is {\bf positive definite over $S$} if $\phi(c^{\dagger})=\phi(c)^*$ and 
\[
\sum_{\{(c, c')\;|\;\dom(c)=\cod(c'^{\dagger})\}}\alpha(c)\phi(c\circ c'^{\dagger})\alpha(c')^*\in R_+
\]
hold for any $S$-valued function $\alpha$ on $\C$ with finite support.
\end{defn}

The following result is a slight generalization of \cite[Theorem 8]{Sai}.

\begin{prop}\label{prop:3-1}
For a $^{\ast}$-subrig $S\subset R$, we define $S':=\{r\in R\;|\;rr_0=r_0r\;(r_0\in S)\}$.
Let $\C$ be a small $\dagger$-category such that $|\C|$ is finite.
Let $\phi:\C\rightarrow S'$ be a positive definite function over $S$. 
Then, $\psi:S[\C]\rightarrow R$ given by $\psi(\iota^c):=\phi(c)$ is a positive $S$-bimodule map, i.e., $\psi$ satisfies $\psi(\alpha\alpha^*)\in R_+$ and $\psi(\alpha^*)=\psi(\alpha)^*$ for any $\alpha\in S[\C]$.
Conversely, if a positive $S$-bimodule map $\psi:S[\C]\rightarrow R$ is given, then the above formula defines a function  $\phi:\C\rightarrow S'$ that is positive definite over $S$.
\end{prop}

\begin{proof}
Since $|\C|$ is finite, every function $\alpha:\C\rightarrow S$ with finite support can be regarded as an element in $S[\C]$ and vice versa. 
By Lemma \ref{lem:3-1}, every $\alpha\in S[\C]$ has the polynomial expression
\[
\alpha=\sum_{c\in\C}\alpha(c)\iota^c=\sum_{c\in\C}\iota^c\alpha(c).
\]
Since $\phi$ is an $S'$-valued map, $\displaystyle\psi(\alpha):=\sum_{c\in\C}\alpha(c)\phi(c)\left(=\sum_{c\in\C}\phi(c)\alpha(c)\right)$ defines a $S$-bimodule map.
Moreover, we have
\begin{align*}
\psi(\alpha^*)&=\psi\left(\sum_{c\in\C}\alpha(c)^*\iota^{c^{\dagger}}\right)=\sum_{c\in\C}\alpha(c)^*\phi(c^{\dagger})=\left(\sum_{c\in\C}\phi(c^{\dagger})^*\alpha(c)\right)^*\\
&=\left(\sum_{c\in\C}\phi(c)\alpha(c) \right)^*\;\;\;\;(\text{because $\phi$ is positive definite})\\
&=\left(\sum_{c\in\C}\alpha(c)\phi(c)\right)^*\;\;\;\;(\text{by $\phi(c)\in S'$})\\
&=\psi(\alpha)^*.
\end{align*}
By Lemma \ref{lem:5-4}, we obtain
\begin{align*}
\alpha\alpha^*&=\left(\sum_{c\in\C}\alpha(c)\iota^{c}\right)\left(\sum_{c'\in\C}\iota^{c'^{\dagger}}\alpha(c')^*\right)=\sum_{\{(c,c')|\dom(c)=\cod(c'^{\dagger})\}}\alpha(c)\iota^{c\circ c'^{\dagger}}\alpha(c')^*,
\end{align*}
and hence 
\begin{align*}
\psi(\alpha\alpha^*)&=\sum_{\{(c,c')|\dom(c)=\cod(c'^{\dagger})\}}\alpha(c)\phi(c\circ c'^{\dagger})\alpha(c')^*\in R_+
\end{align*}
because $\phi$ is positive definite over $S$.

Conversely, $s\iota^c=\iota^c s$ for every $s\in S$. Bimodule
linearity thus gives $s\psi(\iota^c)=\psi(\iota^c)s$.
The adjoint identity for $\psi$ gives
$\phi(c^\dagger)=\phi(c)^*$, and the displayed expansion of
$\psi(\alpha\alpha^*)$ gives the required positivity.
\end{proof}

\begin{rem}\upshape
For $\mathcal C=\mathbb Z^n$, $R=B(H)$ and $S=\mathbb C I_H$,
Proposition~\ref{prop:3-1} gives the algebraic correspondence on Laurent
polynomials underlying \cite[Proposition~4.9]{Pau}. Positivity here is
tested on squares. To see why the map extends to $C(\mathbb T^n)$,
apply the scalar case of that result to $k\mapsto\langle x,\phi(k)x\rangle$.
Its representing measure has mass $\langle x,\phi(0)x\rangle$, so
$|\langle x,\psi(p)x\rangle|\le\|p\|_\infty\langle x,\phi(0)x\rangle$.
The numerical radius bound gives $\|\psi(p)\|\le 2\|\phi(0)\|\,\|p\|_\infty$.
The continuous extension is positive by uniform approximation of square roots.
\end{rem}

\begin{defn}\label{def:3-2}
Let $E$ be a pre-Hilbert $R$-module.
Let $\C$ be a small $\dagger$-category. 
A map $\phi:\C\rightarrow \cL_R^a(E)$ is said to be {\bf completely positive definite} if $\phi(c^{\dagger})=\phi(c)^*$ for every $c\in \C$, and
\[
\sum_{\{(c,c')|\dom(c)=\cod (c'^{\dagger})\}}\la e(c), \phi(c\circ c'^{\dagger})e(c')\ra_{E}\in R_+
\]
for every $E$-valued function $e(\cdot)$ on $\C$ with finite support.
\end{defn}

Here is the main result of this section. 

\begin{thm}\label{thm:category-dilation}
Let $\C$ be a small dagger category with finitely many objects, let $E$
be a pre-Hilbert $R$-module, and let
$\phi:\C\rightarrow\cL_R^a(E)$ be completely positive definite in the
sense of Definition~\ref{def:3-2}.
Then there exist a $\dagger$-category $\cH$ with pre-Hilbert $R$-modules $H_1,\ldots,H_{\#|\C|}$ as objects and adjointable operators as morphisms, a $\dagger$-functor $\rho:\C\rightarrow \cH$ and adjointable operators $V_i:E\rightarrow H_i$ $(i=1,\ldots, \#|\C|)$ such that
\[
\phi(c)=V_i^*\rho(c)V_j\;\;\;\;(c\in\C(C_j, C_i))
\]
holds.
More precisely, the \(Z(R)\)-linear extension \(\psi\) of \(\phi\)
to \(Z(R)[\C]\) admits a factorization
\(\psi(\alpha)=V^*\pi(\alpha)V\) through a single unital
\(*\)-representation \(\pi\) on a pre-Hilbert \(R\)-module \(H\),
with \(V:E\to H\) adjointable.
Writing \(p_i=\pi(\iota^{C_i})\), one may take
\[
    H_i=p_iH,\qquad V_i=p_iV,\qquad
    \rho(c)=\pi(\iota^c)|_{H_j}
    \quad\bigl(c:C_j\to C_i\bigr).
\]
\end{thm}

\begin{proof}
For the empty category the assertion is vacuous. Otherwise the scalar
action gives a unital $^{\ast}$-homomorphism
$Z(R)\to Z(\cL_R^a(E))$, sending $r$ to the operator $e\mapsto er$.
Thus, the same argument as in the proof of Proposition \ref{prop:3-1} shows that the formula $\psi(\iota^c):=\phi(c)$ defines a $Z(R)$-linear map $\psi:Z(R)[\C]\rightarrow \cL_R^a(E)$. Here, $Z(R)[\C]$ is the category algebra of $\C$ over $Z(R)$. 
Regard $\psi$ as a kernel on a singleton with values in
$\cL_{Z(R)}(Z(R)[\C],\cL_R^a(E))$. We verify that it is Hermitian
and completely positive definite.
We first show that $\psi$ is hermitian. For any $\alpha=\sum_{c\in \C}\alpha(c)\iota^c\in Z(R)[\C]$ and $e,e'\in E$, we have
\begin{align*}
&\la \psi(\alpha^*)e, e'\ra=\left\la\psi\left(\sum_{c\in\C}\iota^{c^{\dagger}}\alpha(c)^*\right)e, e'\right\ra=\left\la \left(\sum_{c\in\C}\phi(c^{\dagger})\alpha(c)^*\right)e,e'\right\ra\\
&=\left\la e, \left(\sum_{c\in\C}\alpha(c)\phi(c^{\dagger})^*\right)e'\right\ra\;\;\;\;(\text{because $\cL_R^a(E)$ is a *-algebra over Z(R)})\\
&=\left\la e,\left(\sum_{c\in\C}\alpha(c)\phi(c)\right)e'\right\ra\;\;\;\;(\text{by $\phi(c^{\dagger})=\phi(c)^*$})\\
&=\la e, \psi(\alpha)e'\ra.
\end{align*}
Therefore, $\psi$ is hermitian. Next, we prove that $\psi$ is completely positive definite in the sense of Definition \ref{defn:1-5}.
For any choices of finitely many elements $\alpha_1,\ldots, \alpha_n\in Z(R)[\C]$ and $e_1,\ldots, e_n\in E$, we have 
\begin{align*}
&\sum_{i,j=1}^n\la e_i, \psi(\alpha_i\alpha_j^*)e_j\ra_{E}=\sum_{i,j=1}^n\sum_{\{(c,c')|\dom(c)=\cod(c'^{\dagger})\}}\la e_i, \alpha_i(c)\psi(\iota^{c\circ c'^{\dagger}})\alpha_j(c')^* e_j\ra\\
&=\sum_{\{(c,c')|\dom (c)=\cod(c'^{\dagger})\}}\sum_{i,j=1}^n\la \alpha_i(c)^*e_i, \phi(c\circ c'^{\dagger})\alpha_j(c')^*e_j\ra\;\;\;\;(\text{by $\alpha_i(c)\in Z(R)$})\\
&=\sum_{\{(c,c')|\dom(c)=\cod (c'^{\dagger})\}}\la e(c), \phi(c\circ c'^{\dagger})e(c')\ra\;\;\;\;(\text{set $e(c):=\sum_{i=1}^n\alpha_i(c)^*e_i$}),
\end{align*}
where $e$ has finite support by Lemma~\ref{lem:3-1}. The last sum is in $R_+$ by complete positive definiteness in the sense of
Definition~\ref{def:3-2}.
Therefore, the Kolmogorov decomposition for completely positive definite kernels (Theorem \ref{thm:2-2-0}(iii)) tells us that there exist a pre-Hilbert $R$-module $H$ together with a unital $^{\ast}$-homomorphism $\pi:Z(R)[\C]\rightarrow \cL_R^a(H)$ and an adjointable operator $V\in\cL_R^a(E, H)$ so that
\[
\psi(\alpha)=V^*\pi(\alpha)V
\]
holds. We identify an object 
$C_i\in|\C|$ with the identity arrow $id_{C_i}\in\C$. For an object $C_i\in|\C|$ $(i=1,\ldots,\#|\C|)$, we set $p_i:=\pi(\iota^{C_i})\in\cL_R^a(H)$.
By Lemma \ref{lem:3-1}, we have $\displaystyle \epsilon_{Z(R)[\C]}=\sum_{i=1}^{\#|\C|}\iota^{C_i}$ (see Definition \ref{defn:5-1}).
Since $\pi$ is a unital $^{\ast}$-homomorphism, we can prove that $\{p_1,\ldots,p_{\#|\C|}\}$ is a set of pairwise orthogonal projections such that $I_H=p_1+\cdots +p_{\#|\C|}$.
Set $H_i:=p_iH$ with the restricted form. It is nondegenerate:
if $v,w\in H_i$ pair equally with every vector of $H_i$, then
$\langle u,v\rangle=\langle p_i u,v\rangle
=\langle p_i u,w\rangle=\langle u,w\rangle$ for every $u\in H$,
so $v=w$.
Let $\cH$ denote a $\dagger$-category with $H_1,\ldots, H_{\#|\C|}$ as objects and adjointable operators as morphisms.
Define $\rho:\C\rightarrow\cH$ as follows: 
\begin{itemize}
\item $\rho(C_i):=H_i$ $(i=1,\ldots,\#|\C|)$, 

\item $\rho(c):=\pi(\iota^c)|_{H_j}:H_j\rightarrow H_i$ $(c\in\C(C_j, C_i))$. 
\end{itemize}
Here, we note that $\pi(\iota^c)=p_i\pi(\iota^c)p_j$ holds for every $c\in\C(C_j,C_i)$ because $\pi$ is a homomorphism.
Thus, if $c\in\C(C_j ,C_i)$, then we may regard $\rho(c)$ as an element of $\cL_R^a(H_j, H_i)$.
The multiplication rule in Lemma~\ref{lem:5-4} gives functoriality,
and $p_i|_{H_i}=I_{H_i}$. The adjoint of $\rho(c)$ is
$\pi(\iota^{c^\dagger})|_{H_i}=\rho(c^\dagger)$.
Thus $\rho$ is a dagger functor. Set $V_i:=p_iV:E\to H_i$.
Its adjoint is $V^*|_{H_i}$.
Then, for any $c\in\C(C_j, C_i)$ we have
\begin{align*}
\phi(c)&=\psi(\iota^c)=V^*\pi(\iota^c)V\\
&=V^*p_i\pi(\iota^c)p_jV\;\;\;\;(\text{because $\pi$ is a homomorphism})\\
&=V_i^*\rho(c)V_j.
\end{align*}
\end{proof}

For a discrete group $G$ and a Hilbert space $E$, the operators
$\rho(g)$ extend to unitaries on the Hilbert space completion of the
dilation space. Moreover, $V^*V=\phi(1_G)$ gives
$\|Vx\|^2\le\|\phi(1_G)\|\,\|x\|^2$, so $V$ is bounded into this
completion. This gives the discrete-group case of Naimark's theorem
\cite[Theorem~4.8]{Pau}. 

\begin{rem}[Dilation for arbitrary small dagger categories]\upshape
In the proof of Theorem~\ref{thm:category-dilation}, finiteness of
the object set ensures that every element of \(Z(R)[\C]\) has finite
support and that its unit is a finite sum of identity arrows.
Thus the linear extension of \(\phi\) to \(Z(R)[\C]\) yields a single
representation from which we recover all the object spaces and arrow
maps of the dilation.

On the other hand, the dilation formula itself holds for any small dagger category,
as can be seen by applying the reproducing kernel construction
at each object.

Let \(\phi:\C\to\cL_R^a(E)\) be completely positive definite
in the sense of Definition~\ref{def:3-2}. For each object \(X\), let
\(D_X\) be the set of arrows with source \(X\). The kernel
\[
    k_X(c,d)=\phi(c d^\dagger), \qquad c,d\in D_X,
\]
is hermitian and positive definite. Let \(H_X\) be its reproducing
module from Theorem~\ref{thm:1-1}, and write
\(k^X_c e=k_X(\,\cdot\,,c)e\).
For \(t:X\to Y\), define
\[
    (\rho(t)f)(d)=f(dt), \qquad f\in H_X,\quad d\in D_Y.
\]
Since \(\rho(t)k^X_c e=k^Y_{c t^\dagger}e\), this gives a map
from \(H_X\) to \(H_Y\). The reproducing identity gives
\[
    \langle k^Y_d e,\rho(t)f\rangle_{H_Y}
    =\langle e,f(dt)\rangle_E
    =\langle \rho(t^\dagger)k^Y_d e,f\rangle_{H_X}.
\]
The kernel sections span \(H_Y\), so
\(\rho(t)^*=\rho(t^\dagger)\). Right translation respects
identities and composition, hence \(\rho\) is a dagger functor.

Finally, put \(V_Xe=k^X_{1_X}e\). Its adjoint is evaluation at
\(1_X\), and therefore, for every \(t:X\to Y\),
\[
    V_Y^*\rho(t)V_Xe
    =(\rho(t)V_Xe)(1_Y)
    =(V_Xe)(t)
    =\phi(t)e.
\]
\end{rem}

\section*{Tool and computational resource disclosure}
In accordance with the recommendation of the Leiden Declaration \cite{LeidenDeclaration2026} on Artificial Intelligence and Mathematics, the author discloses the use of GPT-5.6 Sol, Claude Fable 5, and GPT-6.2 Astra to assist in checking and revising the manuscript. The author takes full responsibility for the final manuscript, including the correctness of its mathematical arguments and results and the accuracy and completeness of its references.

\section*{Acknowledgement}
This work was supported by JSPS KAKENHI Grant Numbers JP23H04830, JP24K06771, JP26K17009.





\end{document}